\documentclass[a4paper,11pt,reqno]{amsart}
\usepackage[T1]{fontenc}
\usepackage{lmodern,amssymb,mathtools}
\usepackage[margin=1.08in]{geometry}
\usepackage{microtype,enumitem,booktabs,array,longtable,needspace}
\usepackage{setspace}
\usepackage[authoryear,round]{natbib}
\setcitestyle{aysep={},citesep={;}}
\usepackage[hidelinks]{hyperref}
\newtheorem{theorem}{Theorem}[section]
\newtheorem{proposition}[theorem]{Proposition}
\newtheorem{lemma}[theorem]{Lemma}
\newtheorem{corollary}[theorem]{Corollary}
\theoremstyle{definition}
\newtheorem{definition}[theorem]{Definition}
\newtheorem{example}[theorem]{Example}
\newtheorem{question}[theorem]{Question}
\theoremstyle{remark}
\newtheorem{remark}[theorem]{Remark}
\newcommand{\N}{\mathbb N}
\newcommand{\C}{\mathcal C}
\newcommand{\R}{\mathcal R}
\newcommand{\DCPO}{\mathbf{DCPO}}
\newcommand{\DCPOC}{\mathbf{DCPO}_{C}}
\newcommand{\RetrC}{\operatorname{Retr}(\DCPOC)}
\newcommand{\Sc}{\sigma}
\newcommand{\Sig}{\Sigma}
\newcommand{\up}{\mathord{\uparrow}}
\newcommand{\dn}{\mathord{\downarrow}}
\newcommand{\Fix}{\operatorname{Fix}}
\newcommand{\Kar}{\operatorname{Kar}}
\newcommand{\id}{\operatorname{id}}
\numberwithin{equation}{section}
\setlist[enumerate]{label=\textup{(\arabic*)},leftmargin=*,itemsep=3pt}
\hypersetup{pdftitle={Scott products, retracts and function spaces},
 pdfauthor={Xiaoquan Xu},pdfsubject={Scott products, retracts, function spaces and the Jones--Plotkin problem},
 pdfkeywords={domain theory, Scott topology, retract, Jones--Plotkin problem, continuous valuation, function space, core-compactness}}
\title[Scott products, retracts and function spaces]{Scott products, retracts and function spaces}
\author{Xiaoquan Xu}
\address{School of Computer Information Engineering, Nanchang Institute of Technology, Nanchang 330044, China}
\email{xiqxu2002@163.com}
\date{}
\begin{document}
\begin{abstract}
Compatibility of Scott products provides an order-theoretic route to the Fubini--Tonelli identity for continuous valuations in probabilistic denotational semantics. We investigate the domain constructions supported by a class arising from this approach to the Jones--Plotkin problem. Let $\C$ consist of products of nonempty dcpos with countable complete test families, with all but finitely many factors having least elements, and let $\R$ be its Scott-continuous retract closure. Starting from the finite-product compatibility and Fubini identity established for $\R$ in earlier work, we prove that every pointed object of $\R$ has a pointed ambient representation in $\C$. This yields closure under products with at most finitely many nonpointed factors, liftings and finite nonempty coproducts. We also show that every nonempty dcpo chain belongs to $\R$. For $P\in\R$ and a non-singleton continuous lattice $L$, the function dcpo $[P\to L]$ belongs to $\R$ exactly when the Scott space of $P$ is core-compact. Johnstone's dcpo therefore excludes cartesian closure. More generally, no full enlargement of $\R$ can be both cartesian closed and have compatible finite Scott products. The open-set lattice of Johnstone's dcpo gives explicit failures of equalizers, coequalizers, reflection and coreflection. We also describe the idempotent completion and establish positive results for special valuation spaces. These results identify both the available domain constructions and the function-space limitations of this approach to Fubini identities.
\end{abstract}
\maketitle

\section{Introduction}\label{sec:introduction}
Domain theory provides order-theoretic models of approximation and recursive computation. Dcpos and Scott-continuous maps form the underlying structures, while products, liftings, retracts and function spaces organize the interpretation of data and function types \citep{AbramskyJung}. Continuous subprobability valuations add a mathematical interpretation of probabilistic choice, with missing mass accounting for possible nontermination \citep{JonesPlotkin}. A basic semantic question is whether two independent probabilistic computations can be performed in either order without changing the result.

The Jones--Plotkin problem asks whether the two canonical pairing maps for continuous subprobability valuations on arbitrary dcpos coincide \citep[p.~190]{JonesPlotkin}. Equivalently, one asks whether the associated Fubini identity always holds. In the more general nonnegative form considered here, this identity is
\begin{equation}\label{eq:intro-fubini}
 \int_P\!\left(\int_Q h(p,q)\,d\nu(q)\right)d\mu(p)
 =
 \int_Q\!\left(\int_P h(p,q)\,d\mu(p)\right)d\nu(q),
\end{equation}
where $h:P\times Q\to[0,\infty]$ is Scott continuous and $\mu,\nu$ are continuous valuations. The interchange law is the mathematical condition behind reordering independent random draws, and its uniform validity is connected with commutativity of the valuation monad \citep{JiaCentral,GoubaultJiaTheron}.

For arbitrary dcpos there is a specific obstacle to transferring a topological Fubini theorem to \eqref{eq:intro-fubini}. The Scott topology on an order product can be strictly finer than the ordinary product of the Scott topologies. A Scott-continuous integrand therefore need not be lower semicontinuous for that ordinary product. The topological Fubini--Tonelli theorem applies when these topologies agree \citep[Section~4]{GoubaultJiaTheron}. One line of work obtains interchange laws by using suitable classes of valuations, including minimal and central valuations \citep{JiaCentral,GoubaultJiaTheron}; the distinctions between valuation classes remain significant even on Johnstone's dcpo \citep{GoubaultJia}. The approach studied here keeps all continuous valuations on a specified class of underlying dcpos and establishes the required Scott-product equality for those objects.

The companion paper \citep{XuCompanion} develops this approach using countable complete test families for Scott openness. Such a family consists of directed sets whose suprema detect every upper set that is not Scott open. Put
\[
 \C=\DCPOC,\qquad \R=\RetrC.
\]
An object of $\C$ is a product $\prod_{i\in I}P_i$ of nonempty dcpos, each with a countable complete test family, with all but finitely many factors having least elements. The index set is arbitrary. Only the family of tests is required to be countable; neither the factors nor the individual directed tests need be countable. The category $\R$ consists of Scott-continuous retracts of objects of $\C$, and both categories are full in $\DCPO$.

The companion paper proves that $\R$ is closed under finite products and that, for $P,Q\in\R$,
\begin{equation}\label{eq:intro-compatible}
 \Sc(P\times Q)=\Sc(P)\times\Sc(Q).
\end{equation}
Consequently \eqref{eq:intro-fubini} holds for every pair of continuous valuations on such objects, without any bound on their total masses or on the integrand \citep[Proposition~4.4 and Theorem~4.8]{XuCompanion}. It also establishes $\C\subsetneq\R$ and the inclusion of every continuous lattice in $\R$ \citep[Propositions~4.6 and~4.7]{XuCompanion}. These facts are the starting point of the present paper. Our subject is the structure of the retract class: which familiar domain constructions does it support, and which obstructions remain after idempotents have been split? In particular, we answer the cartesian-closure part of \citet[Question~7.2]{XuCompanion} negatively and settle its function-space question for continuous-lattice codomains.

Our first group of new results supplies positive constructions. Every pointed object of $\R$ can be represented as a retract of a pointed object of $\C$ (Theorem~\ref{pos:pointed-ambient}). It follows that $\R$ is closed under arbitrary products with at most finitely many nonpointed factors, with equality of Scott and product topologies (Theorem~\ref{pos:almost-pointed-products}). We construct liftings and finite nonempty coproducts, establish closure under principal ideals and pointed Scott-open subdcpos, and prove that every nonempty dcpo chain belongs to $\R$ (Theorem~\ref{pos:all-chains}). Thus the retract class admits several constructions used to build semantic domains, beyond the finite-product closure already known.

Function spaces reveal a precise limitation. If $P\in\R$ and $L$ is a non-singleton continuous lattice, then
\begin{equation}\label{eq:intro-functions}
 [P\to L]\in\R
 \quad\Longleftrightarrow\quad
 \Sig P\text{ is core-compact}
\end{equation}
(Theorem~\ref{thm:R-function-continuous-lattice}). The proof combines the classical membership-relation and function-space results of \citet[Section~II-4]{Gierz} with \eqref{eq:intro-compatible}. Johnstone's dcpo $J$ has a countable complete test family, but its Scott space is not core-compact. Hence $J,2\in\C$ whereas $[J\to2]\cong\mathcal O(\Sig J)\notin\R$. The relevant Scott-product obstruction is classical \citep[Example~4.4]{Hertling2022}; its consequence for membership in $\R$, together with the exclusion of any alternative internal exponential, gives the negative answer to cartesian closure.

The obstruction extends to every full enlargement of $\R$ that retains compatible finite Scott products: none can be cartesian closed (Theorem~\ref{thm:R-ccc-product-no-go}). This gives a constraint on combining the present topological route to Fubini identities with unrestricted higher-order function spaces. The constraint concerns Scott-product compatibility in a category containing $J$; it does not assert an incompatibility between Fubini identities and cartesian closure in general. Nor do the pairwise Fubini identities establish that the valuation functor maps $\R$ into itself. Closure under that probabilistic type constructor is a separate question. We prove reductions using retracts, positive results for both valuation functors on chains, and a positive result for unrestricted continuous valuations on antichains.

Finally, the lattice $\mathcal O(\Sig J)$ gives explicit equalizer and coequalizer obstructions and rules out both reflection and coreflection of $\R$ in $\DCPO$. These failures persist even though every idempotent splits. The identification $\R\simeq\Kar(\C)$ uses the standard idempotent-completion construction; we record its concrete form and its pointwise dcpo enrichment to organize the structural results. Throughout, we distinguish properties inherited from the companion paper and classical domain theory from the additional constructions and obstructions proved here.

Section~\ref{sec:preliminaries} recalls the test-family definitions and the companion product theorem. Section~\ref{sec:idempotents} describes the retract class and its idempotents. Section~\ref{sec:positive} proves the positive closure results. Sections~\ref{sec:functions} and~\ref{sec:obstructions} treat function spaces and categorical obstructions. Section~\ref{sec:valuations} relates these results to valuations, and Section~\ref{sec:comparison} concludes with a comparison and further questions.

\section{Preliminaries and the product class}\label{sec:preliminaries}
All posets, dcpos and directed sets are nonempty, unless a set is explicitly allowed to be empty. A directed set is a nonempty subset in which every pair has an upper bound in the subset. A dcpo is a poset in which every directed subset has a supremum. All morphisms are Scott-continuous maps, equivalently monotone maps preserving directed suprema. In particular, maps between pointed objects are not required to preserve their least elements. We work with the usual axiom of choice.

We write $\mathbf1$ for a one-point dcpo, $2=\{0<1\}$ for the two-point chain, and $\N=\{0,1,2,\ldots\}$. Products carry the coordinatewise order, and the empty product is $\mathbf1$. An upper set $U\subseteq P$ is Scott open if $\sup D\in U$ implies $D\cap U\neq\varnothing$ for every directed $D\subseteq P$. The Scott topology is denoted by $\Sc(P)$ and the corresponding space by $\Sig P$. Scott-closed sets are the lower sets closed under directed suprema. Principal ideals and filters are written $\dn p$ and $\up p$.

For $x,y$ in a dcpo, $x\ll y$ means that every directed set with supremum above $y$ has a member above $x$. An element $x$ is compact if $x\ll x$. A dcpo is continuous if the elements way below each $y$ form a directed set with supremum $y$, and algebraic if its compact elements below each $y$ have that property. A continuous lattice is a complete lattice that is continuous as a dcpo. We use \citet{AbramskyJung} and \citet{Gierz} for standard background.

\begin{definition}\label{def:tests}
A \emph{complete test family} on a dcpo $P$ is a family $\mathcal D$ of directed subsets of $P$ such that an upper set $U$ is Scott open if and only if
\[
 \sup D\in U\ \Longrightarrow\ D\cap U\neq\varnothing
 ~(D\in\mathcal D).
\]
The family may be empty. We say that $P$ has a \emph{countable complete test family} if such a family can be chosen at most countable.
\end{definition}

The following facts are recalled from \citet[Lemmas~2.3 and~2.5--2.7]{XuCompanion}; we include short proofs.

\begin{lemma}\label{lem:basic-tests}
The following facts hold.
\begin{enumerate}
\item A dcpo has an empty complete test family if and only if every directed subset has a greatest element, equivalently if and only if every element is compact.
\item The countable-test property passes to Scott-continuous retracts and to nonempty Scott-closed subdcpos.
\item If $x$ is an unattained directed supremum in $P$, then every complete test family on $P$ contains a test with supremum $x$.
\end{enumerate}
\end{lemma}
\begin{proof}
For (1), an empty family means that every upper set is Scott open. Apply this to $\up\sup D$ to see that $\sup D\in D$. The converse is immediate. The same observation gives the equivalence with compactness of every element. We call such a dcpo \emph{Noetherian} in the order-theoretic sense; in particular every antichain is Noetherian.

For the retract assertion in (2), let $e:Q\to P$ and $r:P\to Q$ satisfy $re=\id_Q$, and let $\mathcal D$ be complete on $P$. The sets $r(D)$, $D\in\mathcal D$, form a complete family on $Q$. Indeed, if an upper set $U\subseteq Q$ is not Scott open, a directed witness to this failure, mapped by $e$, shows that $r^{-1}(U)$ is not Scott open in $P$. A test detecting the latter failure has an image under $r$ detecting the former.

Now let $F\subseteq P$ be nonempty and Scott closed. Retain from $\mathcal D$ the tests contained in $F$. For an upper subset $V$ of $F$, put $\widetilde V=V\cup(P\setminus F)$. If $V$ is not Scott open in $F$, then $\widetilde V$ is an upper set that is not Scott open in $P$. A test $D$ detecting this failure is contained in $F\setminus V$. Its supremum is in $F$, since $F$ is Scott closed, and hence lies in $V$. The retained family is therefore complete on $F$.

For (3), the upper set $P\setminus(\dn x\setminus\{x\})$ is not Scott open. Any test detecting this failure is contained in $\dn x\setminus\{x\}$ and has supremum $x$.
\end{proof}

\begin{definition}\label{def:classes}
Let $\C=\DCPOC$ be the replete full subcategory of $\DCPO$ whose objects are order isomorphic to products $\prod_{i\in I}P_i$, where each $P_i$ has a countable complete test family and all but finitely many $P_i$ have least elements. Let $\R=\RetrC$ be the replete full subcategory of Scott-continuous retracts of objects of $\C$. Thus $P\in\R$ means that there are $A\in\C$ and Scott-continuous maps
\[
 e:P\longrightarrow A,~ r:A\longrightarrow P,
 ~ re=\id_P.
\]
The pointed objects of these categories form the full subcategories $\C_\bot$ and $\R_\bot$.
\end{definition}

\begin{theorem}[Product theorem from the companion manuscript]\label{thm:companion-products}
Let $(P_i)_{i\in I}$ be nonempty dcpos with countable complete test families. If all but finitely many $P_i$ are pointed, then
\[
 \Sc\!\left(\prod_{i\in I}P_i\right)
 =\prod_{i\in I}\Sc(P_i).
\]
Consequently, if $(A_j)_{j\in J}$ are objects of $\C$ and all but finitely many $A_j$ are pointed, their order product belongs to $\C$ and has the product Scott topology.
\end{theorem}
\begin{proof}
The first assertion follows from \citet[Theorem~3.1 and Corollary~3.7]{XuCompanion}. For the consequence, choose representing products for the $A_j$. A nonempty product is pointed exactly when each factor is pointed. Flattening the representations therefore gives only finitely many nonpointed factors. Apply the first assertion to the flattened family and regroup the ordinary product topologies.
\end{proof}

\begin{remark}\label{rem:tests-not-membership}
The definition of $\C$ requires countable test families on its chosen factors. It does not require a countable test family on the resulting product. For example, $\mathcal P(\N)\cong2^{\N}$ belongs to $\C$, but every infinite subset of $\N$ is an unattained supremum of its finite subsets. Lemma~\ref{lem:basic-tests}(3) shows that $\mathcal P(\N)$ has no countable complete test family.
\end{remark}

\section{Retracts, idempotents and classical objects}\label{sec:idempotents}

We first recall the finite-product and continuous-lattice properties established in \citet[Propositions~4.4, 4.6 and~4.7]{XuCompanion}, including proofs for completeness.

\begin{proposition}\label{prop:R-basic}
The category $\R$ is closed under Scott-continuous retracts and finite products in $\DCPO$. Its Scott-space functor preserves finite products.
\end{proposition}
\begin{proof}
Retractions compose. For finitely many retractions $P_j\mathrel{\mathop{\longrightarrow}^{e_j}}A_j\mathrel{\mathop{\longrightarrow}^{r_j}}P_j$, with $A_j\in\C$, their product is a retraction through $\prod_jA_j\in\C$. If $U$ is Scott open in $\prod_jP_j$, then $r^{-1}(U)$ is Scott open in $\prod_jA_j$ and hence product open by Theorem~\ref{thm:companion-products}. Since $e$ is continuous for the ordinary product topologies,
\[
 U=e^{-1}\bigl(r^{-1}(U)\bigr)
\]
is product open. The reverse topology inclusion always follows from continuity of the coordinate projections. The empty product belongs to $\C$.
\end{proof}

\begin{proposition}\label{prop:continuous-lattices}
Every continuous lattice belongs to $\R$. Moreover, $\C\subsetneq\R$.
\end{proposition}
\begin{proof}
For a continuous lattice $L$, define
\[
 a:L\to\mathcal P(L),~ a(x)=\{y:y\ll x\},
 ~ b:\mathcal P(L)\to L,~ b(S)=\bigvee S.
\]
The powerset lattice belongs to $\C$, because it is a power of $2$. The map $b$ preserves arbitrary unions as joins. Interpolation of the way-below relation gives
\[
 a(\sup D)=\bigcup_{d\in D}a(d)
\]
for every directed $D\subseteq L$: if $y\ll\sup D$, choose $z$ with $y\ll z\ll\sup D$, then $z\leq d$ for some $d\in D$. Thus $a$ and $b$ are Scott continuous, and continuity of $L$ gives $ba=\id_L$. This is the classical powerset retraction \citep{Gierz}.

To see strictness, take $I=[0,1]$ with its usual order. Each $x\in(0,1]$ is an unattained directed supremum, so $I$ has no countable complete test family by Lemma~\ref{lem:basic-tests}(3). A product that is a chain can have at most one nonsingleton factor: two such factors would give incomparable points. Consequently a nonempty dcpo chain belongs to $\C$ exactly when it has a countable complete test family. Hence $I\notin\C$, whereas $I$ is a continuous lattice and belongs to $\R$.
\end{proof}

\begin{theorem}[Idempotent representation]\label{thm:karoubi}
The category $\R$ is idempotent complete and is equivalent to the Karoubi envelope $\Kar(\C)$. Explicitly, an object of $\R$ is, up to isomorphism, the fixed-point dcpo of a Scott-continuous idempotent on an object of $\C$. The equivalence preserves the pointwise dcpo orders on hom-sets and their directed suprema.
\end{theorem}
\begin{proof}
An object of $\Kar(\C)$ is a pair $(A,u)$ with $A\in\C$ and $u:A\to A$ Scott continuous and $u^2=u$. A morphism $f:(A,u)\to(B,v)$ is a Scott-continuous map $f:A\to B$ with $f=vfu$; its identity is $u$. Let
\[
 \Fix(u)=\{a\in A:u(a)=a\}=u(A).
\]
This set is nonempty and closed under directed suprema calculated in $A$, since $u$ preserves them. Its inclusion $i_u$ and the map $u:A\to\Fix(u)$ form a retraction. Thus $\Fix(u)\in\R$.

A morphism $f$ restricts to a Scott-continuous map $\Fix(u)\to\Fix(v)$. Conversely, any Scott-continuous $h:\Fix(u)\to\Fix(v)$ extends uniquely to a morphism of the indicated form, namely $i_vhu$. These constructions give mutually inverse order isomorphisms on hom-sets and preserve directed suprema pointwise. If $P$ is a retract of $A$ via $e,r$, then $u=er$ is idempotent and $e$ identifies $P$ with $\Fix(u)$, giving essential surjectivity.

Finally, if $w:P\to P$ is idempotent with $P\in\R$, the same fixed-point construction makes $\Fix(w)$ a retract of $P$. Retract closure puts it in $\R$, so $w$ splits there.
\end{proof}

\begin{remark}\label{rem:karoubi-standard}
The categorical identification in Theorem~\ref{thm:karoubi} is the standard idempotent-splitting completion; see \citet[Section~5.8]{Kelly}. It has the usual universal property: a functor from $\C$ to an idempotent-complete category extends across this completion, uniquely up to natural isomorphism. The explicit description above records the additional pointwise dcpo structure. We use ``idempotent completion'' here in its ordinary categorical sense and do not identify it with a more general enriched Cauchy completion.
\end{remark}

\begin{proposition}\label{prop:enrichment}
The category $\R$ is enriched over $\DCPO$, and the Scott-space functor $\Sig:\R\to\mathbf{Top}_0$ is fully faithful.
\end{proposition}
\begin{proof}
For any dcpos $P,Q$, the Scott-continuous maps $[P\to Q]$ form a nonempty dcpo under pointwise order. If $(f_i)$ is directed, then
\[
 \left(\sup_i f_i\right)(\sup D)
 =\sup_i\sup_{d\in D}f_i(d)
 =\sup_{d\in D}\sup_i f_i(d).
\]
Both iterated suprema exist because the common family is directed. For a directed family of composable pairs $(g_i,f_i)$, the same argument, together with directedness of the index pairs, gives
\[
 (\sup_i g_i)\circ(\sup_i f_i)=\sup_i(g_i\circ f_i).
\]
Composition is therefore Scott continuous. Since $\R$ is full, these are its hom-dcpos. This enrichment does not assert that the hom-dcpos are objects of $\R$.

A topologically continuous map between Scott spaces is monotone for their specialization orders. If $f:P\to Q$ is such a map and $s=\sup D$, put $t=\sup f(D)$. Monotonicity gives $t\leq f(s)$. If $f(s)\nleq t$, the Scott-open set $Q\setminus\dn t$ has inverse image containing $s$ and disjoint from $D$, a contradiction. Thus $f(s)=t$. The converse, that a monotone directed-supremum-preserving map is continuous for Scott topologies, is immediate. This proves full faithfulness.
\end{proof}

\section{Positive closure properties}\label{sec:positive}

For a dcpo $A$, the notation $A_\bot$ means that a \emph{fresh} least
element $\bot_*$ is adjoined, even when $A$ already has a least element.

\subsection{Pointed ambient objects and lifting}

\begin{lemma}\label{pos:test-lifting}
If a dcpo $A$ admits a countable complete test family, then so does
$A_\bot$.  The same assertion holds for every nonempty Scott-open
subdcpo of $A$.
\end{lemma}
\begin{proof}
Let $\mathcal D$ be a complete test family on $A$.  Regard its members
as directed subsets of $A_\bot$.  An upper subset containing $\bot_*$
is the whole dcpo.  An upper subset not containing $\bot_*$ is a
subset of $A$, and it is Scott open in $A_\bot$ exactly when it is
Scott open in $A$.  Indeed, a directed subset of $A_\bot$ whose
supremum is in $A$ has a nonempty, cofinal intersection with $A$.
Thus $\mathcal D$ is still a complete test family.

Now let $U$ be nonempty and Scott open in $A$.  Directed suprema of
subsets of $U$ are calculated in $A$, so $U$ is a dcpo.  For every
$D\in\mathcal D$ with $\sup D\in U$, the set $D\cap U$ is nonempty
and cofinal in $D$, and is directed.  The family
\[
 \{D\cap U:D\in\mathcal D,\ \sup D\in U\}
\]
is complete on $U$.  To see this, an upper subset $V$ of $U$ is
also upper in $A$, because $U$ is upper.  If $V$ fails Scott openness
in $U$, it fails Scott openness in $A$; a test $D$ detecting that
failure has $\sup D\in V\subseteq U$, and $D\cap U$ detects the
same failure in $U$.  Countability is preserved in both constructions.
\end{proof}

\begin{lemma}\label{pos:finite-bottom-completion}
Every $A\in\mathcal C$ is order isomorphic to a nonempty Scott-open
upper subdcpo of a pointed object $\widehat A\in\mathcal C$.
The inclusion preserves directed suprema.
\end{lemma}
\begin{proof}
Choose $A=\prod_{i\in I}A_i$ as in the definition of $\mathcal C$,
and put
\[
 E=\{i\in I:A_i\text{ has no least element}\}.
\]
This set is finite.  Replace $A_i$ by $(A_i)_\bot$ for $i\in E$, leaving
the other factors unchanged, and take the product $\widehat A$.
Lemma~\ref{pos:test-lifting} shows that $\widehat A\in\mathcal C$,
and every factor now has a least element.

Each $A_i$ is Scott open in $(A_i)_\bot$: a directed supremum
different from the fresh bottom has a member different from it.
The original product $A$ is consequently the inverse image of
these Scott-open sets in the finitely many coordinates in $E$,
and hence is Scott open in $\widehat A$.  It is upper, and directed
suprema agree with those of $\widehat A$.  If $E$ is empty, this
construction simply gives $\widehat A=A$.
\end{proof}

\begin{theorem}\label{pos:pointed-ambient}
Every pointed object of $\mathcal R$ is a Scott-continuous retract
of a pointed object of $\mathcal C$.
\end{theorem}
\begin{proof}
Let $P\in\mathcal R$ have least element $\bot_P$, and choose
Scott-continuous maps $e:P\to A$ and $r:A\to P$, with
$A\in\mathcal C$ and $re=\operatorname{id}_P$.  Embed $A$ in
$\widehat A$ as in Lemma~\ref{pos:finite-bottom-completion}.  Extend
$r$ to
\[
 \widehat r(b)=
 \begin{cases}
 r(b),&b\in A,\\
 \bot_P,&b\notin A.
 \end{cases}
\]
This extension is monotone because $A$ is upper.  If a directed
set has supremum outside $A$, all its members are outside $A$.
If its supremum is in $A$, its intersection with $A$ is nonempty
and cofinal because $A$ is Scott open.  These two cases show that
$\widehat r$ preserves directed suprema.  The composite of $e$
with the inclusion into $\widehat A$ is Scott continuous and is
a section of $\widehat r$.
\end{proof}

\begin{theorem}\label{pos:lifting}
If $P\in\mathcal R$, then $P_\bot\in\mathcal R_\bot$.
\end{theorem}
\begin{proof}
Choose a retraction $P\mathrel{\mathop{\longrightarrow}^{e}}A
\mathrel{\mathop{\longrightarrow}^{r}}P$ through $A\in\mathcal C$,
and form the pointed object $\widehat A$ of
Lemma~\ref{pos:finite-bottom-completion}.  Let $2=\{0<1\}$ and
put $B=2\times\widehat A\in\mathcal C$.  Define
\[
 \widetilde e(\bot_*)=(0,\bot_{\widehat A}),~
 \widetilde e(p)=(1,e(p))~(p\in P),
\]
and
\[
 \widetilde r(t,b)=
 \begin{cases}
 r(b),&t=1\text{ and }b\in A,\\
 \bot_*,&\text{otherwise}.
 \end{cases}
\]
The active set $\{1\}\times A$ is Scott open and upper in $B$.
The directed-supremum argument in
Theorem~\ref{pos:pointed-ambient} therefore proves continuity of
$\widetilde r$.  The map $\widetilde e$ is monotone; a directed
subset of $P_\bot$ either consists of $\bot_*$ alone or has a
nonempty cofinal intersection with $P$, which proves preservation
of directed suprema.  Finally
$\widetilde r\widetilde e=\operatorname{id}_{P_\bot}$.
The extra $2$ coordinate keeps the fresh bottom distinct from
every old point even when $A$ was already pointed.
\end{proof}

\subsection{Products and coproducts}

\begin{theorem}\label{pos:almost-pointed-products}
Let $(P_j)_{j\in J}$ be a family of objects of $\mathcal R$.
If all but finitely many $P_j$ are pointed, then
\[
 \prod_{j\in J}P_j\in\mathcal R,
 ~
 \sigma\!\left(\prod_{j\in J}P_j\right)
 =\prod_{j\in J}\sigma(P_j).
\]
In particular, $\mathcal R_\bot$ is closed under arbitrary
products, and its Scott-space functor preserves them.
\end{theorem}
\begin{proof}
For each $j$, choose a retraction $P_j
\mathrel{\mathop{\longrightarrow}^{e_j}}A_j
\mathrel{\mathop{\longrightarrow}^{r_j}}P_j$, with
$A_j\in\mathcal C$.  For pointed $P_j$, take $A_j$ pointed by
Theorem~\ref{pos:pointed-ambient}.  The product theorem for
$\mathcal C$ yields
\[
 A=\prod_jA_j\in\mathcal C,
 ~ \sigma(A)=\prod_j\sigma(A_j).
\]
The coordinatewise maps $e=\prod_je_j$ and $r=\prod_jr_j$
preserve directed suprema and satisfy $re=\operatorname{id}$,
so $P=\prod_jP_j\in\mathcal R$.

For a Scott-open $W\subseteq P$, the set $r^{-1}(W)$ is Scott
open in $A$ and hence open for $\prod_j\sigma(A_j)$.  The map
$e:\prod_j\Sigma P_j\to\prod_j\Sigma A_j$ is continuous for
the ordinary product topologies.  Thus
$W=e^{-1}(r^{-1}(W))$ is open for $\prod_j\sigma(P_j)$.
The reverse topology inclusion always holds.  The empty product
is the one-point dcpo and causes no exception.
\end{proof}

\begin{proposition}\label{pos:coproduct-from-product}
Let $(P_j)_{j\in J}$ be a nonempty family of objects of
$\mathcal R$.  If their order product belongs to $\mathcal R$,
then their disjoint union belongs to $\mathcal R$ and is their
categorical coproduct there.  Consequently $\mathcal R$ has all
finite nonempty coproducts and all nonempty coproducts of families
with all but finitely many members pointed.  In particular, it
contains arbitrary nonempty coproducts of continuous lattices.
\end{proposition}
\begin{proof}
Put $B=\prod_jP_j\in\mathcal R$, choose a point $b_j\in P_j$
for each $j$, and regard $J$ as an antichain.  The antichain is
Noetherian and therefore belongs to $\mathcal C$.  Finite-product
closure gives $J\times B\in\mathcal R$.  Define
\[
 e(j,p)=(j,b[j:=p]),~
 r(j,x)=(j,x_j),
\]
where $b[j:=p]$ is obtained by replacing the $j$th coordinate of
$b$ by $p$.  Directed subsets of a disjoint union are contained
in one summand, so both maps are Scott continuous and $re$ is
the identity.  Hence $\coprod_jP_j\in\mathcal R$.  Disjoint
unions are the coproducts of nonempty dcpos with Scott-continuous
maps; fullness gives the same universal property in
$\mathcal R$.  Apply Theorem~\ref{pos:almost-pointed-products}
for the stated sufficient conditions.
\end{proof}

\begin{remark}\label{pos:no-empty-coproduct}
The word ``nonempty'' cannot be dropped when speaking of
coproducts in this category: $\mathcal R$ has no initial object.
Indeed, every object is nonempty and has two distinct constant
Scott-continuous maps to $2\in\mathcal R$.  No assertion about
arbitrary nonempty coproducts without the displayed sufficient
condition is made here.
\end{remark}

\subsection{Principal ideals, pointed open subdcpos and intervals}

\begin{proposition}\label{pos:principal-ideals}
If $P\in\mathcal R$ and $p\in P$, then
$\mathord\downarrow p\in\mathcal R$.
\end{proposition}
\begin{proof}
Take a retraction $P\mathrel{\mathop{\longrightarrow}^{e}}A
\mathrel{\mathop{\longrightarrow}^{r}}P$ through an object of
$\mathcal C$.  The maps restrict to a retraction
\[
 \mathord\downarrow p
 \mathrel{\mathop{\longrightarrow}^{e}}
 \mathord\downarrow e(p)
 \mathrel{\mathop{\longrightarrow}^{r}}
 \mathord\downarrow p.
\]
Directed suprema in each principal ideal agree with the ambient
ones.  Principal ideals of objects of $\mathcal C$ belong to
$\mathcal C$: in a representing product the principal ideal
is the product of the coordinate principal ideals; countable
test families restrict to nonempty Scott-closed subdcpos and
least elements of pointed factors are retained.  The restricted
retraction therefore proves the assertion.
\end{proof}

\begin{proposition}\label{pos:pointed-open-subdcpos}
Let $P\in\mathcal R$, and let $U\subseteq P$ be a nonempty
Scott-open subset. If $U$ has a least element in the induced order,
then $U\in\mathcal R$. In particular,
if $p$ is a compact element of $P\in\mathcal R$, then
$\mathord\uparrow p\in\mathcal R$.
\end{proposition}
\begin{proof}
Let $U$ be Scott open in $P\in\mathcal R$ and have least
element $u$.  Choose a retraction through
$A=\prod_iA_i\in\mathcal C$.  The inverse image $r^{-1}(U)$
is Scott open in $A$, hence open for the product of the
coordinate Scott topologies.  Choose a basic open rectangle
\[
 B=\prod_iV_i,~
 e(u)\in B\subseteq r^{-1}(U),
\]
where each $V_i$ is nonempty and Scott open in $A_i$, and
$V_i=A_i$ except at finitely many coordinates.
By Lemma~\ref{pos:test-lifting}, each $V_i$ admits a countable
complete test family.  Only finitely many factors with least
elements can have lost their least elements, so $B\in\mathcal C$.
The rectangle is upper.  Consequently $e(U)\subseteq B$,
because $e(u)\leq e(x)$ for every $x\in U$.
The maps $e|_U:U\to B$ and $r|_B:B\to U$ are Scott
continuous and split, giving the result.  Finally,
$\mathord\uparrow p$ is Scott open exactly when $p$ is compact.
\end{proof}

\begin{proposition}\label{pos:join-intervals}
Let $P\in\mathcal R$ and $p\in P$.  If $p\vee x$ exists for
every $x\in P$, then $\mathord\uparrow p\in\mathcal R$.
If $p\leq q$ and $p\vee x$ exists for every $x\leq q$, then
$[p,q]\in\mathcal R$.  In particular, both conclusions hold
in every dcpo join-semilattice belonging to $\mathcal R$.
\end{proposition}
\begin{proof}
The inclusion of $\mathord\uparrow p$ in $P$ is a section of
$x\mapsto p\vee x$.  For every directed $D\subseteq P$,
\[
 p\vee\sup D=\sup\{p\vee d:d\in D\},
\]
because the two sides have precisely the same upper bounds.
Thus this is a Scott-continuous retraction.  For the second
assertion use the same construction on
$\mathord\downarrow q\in\mathcal R$; joins with $p$ remain
below $q$.  Closure under retracts proves the result.
\end{proof}

\subsection{Every dcpo chain belongs to the retract class}

\begin{theorem}\label{pos:all-chains}
Every nonempty dcpo that is a chain belongs to $\mathcal R$.
\end{theorem}
\begin{proof}
We first recall directly why a complete chain is a continuous
lattice.  Its least element is compact.  If $y<x$, then $y\ll x$:
a directed set with supremum at least $x$ cannot have all its
elements strictly below $y$.  Now let $x$ be nonleast.  Its
strict lower set is nonempty and directed.  If its supremum is
strictly below $x$, that supremum is the immediate predecessor
of $x$, and $x$ is compact.  Otherwise the strict lower set has
supremum $x$.  These cases give continuity at every point.

Let $P$ be a nonempty dcpo chain.  Every nonempty subset of $P$
is directed, so it has a supremum.  If $P$ has a least element,
it is a complete chain and hence a continuous lattice, which
belongs to $\mathcal R$ by Proposition~\ref{prop:continuous-lattices}.

Suppose that $P$ has no least element.  Adjoining a fresh bottom
gives a complete chain $L=P_\bot$, hence again $L\in\mathcal R$.
Choose a strictly decreasing coinitial family
$(a_\alpha)_{\alpha<\kappa}$ in $P$, indexed by a limit ordinal.
Such a family is obtained by transfinite recursion: unless the
previously chosen points are coinitial, choose a point strictly
below all of them; the recursion stops before the successor
cardinal of $|P|$.  Since $P$ has no least element, termination
cannot occur at a successor stage.  Every $p\in P$ therefore
has $a_\alpha<p$ for some $\alpha<\kappa$.

Let $K=\kappa^{\mathrm{op}}$.  Every nonempty subset of $K$
has a greatest element, so $K$ is a Noetherian dcpo and belongs
to $\mathcal C$.  Define
\[
 n(p)=\min\{\alpha<\kappa:a_\alpha<p\},~
 e(p)=(n(p),p),~
 r(\alpha,x)=\max\{a_\alpha,x\}.
\]
The last maximum belongs to $P$ even when $x$ is the fresh
bottom of $L$.  The map $n:P\to K$ is monotone, and
\[
 n^{-1}(\mathord\uparrow_K\alpha)
 =\{p\in P:a_\alpha<p\}
\]
is Scott open: if $\sup D>a_\alpha$, then some $d\in D$
satisfies $d>a_\alpha$, since otherwise $a_\alpha$ would be an
upper bound of $D$. These principal upper sets form a basis for the
Alexandrov Scott topology of $K$, so $n$, and hence $e$, is
Scott continuous.

The map $r$ is monotone, since $a_\alpha$ decreases with $\alpha$.
For completeness, $r$ preserves directed suprema.  If
$D\subseteq K\times L$ is directed with supremum $(\alpha,x)$,
the $K$-coordinate $\alpha$ is attained; the points of $D$
above one point with this coordinate form a cofinal subset
whose $K$-coordinate is constantly $\alpha$.  On this subset
the map is $x\mapsto\max\{a_\alpha,x\}$, which preserves
directed suprema.  Thus $r$ is Scott continuous, and
$re(p)=p$.  Since $K\times L\in\mathcal R$ and
$\mathcal R$ is closed under retracts, $P\in\mathcal R$.
\end{proof}

\begin{remark}\label{pos:scope-continuous}
The chain theorem does not settle membership of arbitrary
continuous dcpos.  Results established here, together with the
previous manuscript, include all continuous lattices, all dcpo
chains, all continuous dcpos with at most countably many
noncompact elements \citep[Proposition~3.5]{XuCompanion}, all Noetherian dcpos, and the products,
retracts, liftings, principal ideals and coproducts justified
above.  The theorem that every continuous dcpo is a retract of
an algebraic dcpo is insufficient by itself: membership of all
algebraic dcpos in $\mathcal R$ has not been established here.
Similarly, the Scott-open inheritance in
Lemma~\ref{pos:test-lifting} is a statement about the test-family
property, not a proof that all Scott-open subdcpos of objects
of $\mathcal R$ belong to $\mathcal R$.
\end{remark}

\begin{corollary}[Generation of the retract class]\label{cor:generation}
The category $\R$ is the smallest replete full subcategory of $\DCPO$ containing all dcpos with countable complete test families and closed under Scott-continuous retracts, finite products, and arbitrary products of its pointed objects.
\end{corollary}
\begin{proof}
The preceding results give these properties for $\R$. Conversely, a category with the stated properties contains every defining product for $\C$: separate its finitely many nonpointed factors from its pointed factors and then take a finite product. Closure under retracts then forces it to contain $\R$.
\end{proof}

\begin{remark}[Full pointed subcategories and strict maps]\label{rem:strict-lifting}
Theorem~\ref{pos:pointed-ambient} gives the objectwise identity
\[
 \R_\bot=\operatorname{Retr}(\C_\bot),
\]
where retracts use all Scott-continuous maps. The lifting construction also gives an adjunction if the maps in the pointed target category are required to be strict. Namely, let $\R_{\bot!}$ have the pointed objects of $\R$ and only maps preserving least elements. Every map $f:P\to Q$, with $P\in\R$ and $Q\in\R_\bot$, extends uniquely to a strict map $P_\bot\to Q$ by sending the fresh bottom to $\bot_Q$. Thus lifting is left adjoint to the forgetful functor $\R_{\bot!}\to\R$. This is the restriction of the standard lifting adjunction \citep[Section~3.2.5]{AbramskyJung}.

It does not make the full inclusion $\R_\bot\hookrightarrow\R$ reflective. Indeed, let $A=\{a,b\}$ be an antichain. A hypothetical reflection $\eta:A\to Q$ into the full pointed subcategory would have to extend both maps $A\to2$ taking values $(0,1)$ and $(1,0)$. Hence $\eta(a)$ and $\eta(b)$ would be incomparable, so neither would be $\bot_Q$. The constant map $Q\to2$ with value $1$ and the characteristic map of the Scott-open set $Q\setminus\{\bot_Q\}$ would then be distinct extensions of the same map on $A$, contradicting uniqueness.
\end{remark}

\Needspace{13\baselineskip}
\section{Function spaces and cartesian closure}\label{sec:functions}

For dcpos $P,Q$, let $[P\to Q]$ be the dcpo of Scott-continuous
maps with its pointwise order. A space $X$ is \emph{core-compact}
if its lattice $\mathcal O(X)$ of open subsets is continuous.
We write $2=\{0<1\}$.

\begin{lemma}\label{lem:R-membership-evaluation}
For every dcpo $P$, the membership relation
\[
 E_P=\{(x,U)\in P\times\mathcal O(\Sig P):x\in U\}
\]
is Scott open. If
\[
 \Sc(P\times\mathcal O(\Sig P))
 =\Sc(P)\times\Sc(\mathcal O(\Sig P)),
\]
then $\Sig P$ is core-compact.
\end{lemma}
\begin{proof}
The set $E_P$ is upper. Let $\mathcal D$ be a directed set of
pairs with supremum $(x,U)\in E_P$. The supremum of the second
projection is its union, so there is $(x_i,U_i)\in\mathcal D$
with $x\in U_i$. Scott openness of $U_i$ gives a pair
$(x_j,U_j)\in\mathcal D$ with $x_j\in U_i$. A common upper
bound $(x_k,U_k)$ of these two pairs in $\mathcal D$ satisfies
$x_k\in U_k$. Thus $E_P$ is Scott open.

Assume the topology equality. Given $x\in U\in\mathcal O(\Sig P)$,
choose $V\in\Sc(P)$ and
$\mathcal H\in\Sc(\mathcal O(\Sig P))$ such that
$x\in V$, $U\in\mathcal H$ and $V\times\mathcal H\subseteq E_P$.
We claim that $V\ll U$ in $\mathcal O(\Sig P)$.
If $(U_i)$ is a directed family of open sets with
$U\subseteq\bigcup_iU_i$, upperness and Scott openness of
$\mathcal H$ give an index $i$ with $U_i\in\mathcal H$.
The rectangle inclusion then yields $V\subseteq U_i$.
This proves the claim.

Consequently every open $U$ is the union of the opens way below
$U$. This family is directed: the empty open belongs to it, and
finite unions of opens way below $U$ are again way below $U$.
Hence $\mathcal O(\Sig P)$ is continuous.
\end{proof}

The preceding lemma is the membership-relation argument behind the
classical core-compactness criterion; see
\citet[Theorems~II-4.10 and~II-4.13]{Gierz}.

\Needspace{6\baselineskip}
\begin{theorem}\label{thm:R-open-lattice}
Let $P\in\R$. The following conditions are equivalent:
\begin{enumerate}
\item $\mathcal O(\Sig P)\in\R$;
\item $[P\to2]\in\R$;
\item $\Sig P$ is core-compact.
\end{enumerate}
\end{theorem}
\begin{proof}
Characteristic functions give an order isomorphism
$\mathcal O(\Sig P)\cong[P\to2]$, proving the equivalence of
the first two conditions. If the first condition holds, the
Scott-product equality for pairs of objects of $\R$ and
Lemma~\ref{lem:R-membership-evaluation} imply the third.
Conversely, the third condition says that
$\mathcal O(\Sig P)$ is a continuous lattice, and every
continuous lattice belongs to $\R$.
\end{proof}

\begin{lemma}\label{lem:R-two-retract}
If a dcpo $Q$ contains a strictly comparable pair $a<b$, then
$2$ is a Scott-continuous retract of $Q$.
\end{lemma}
\begin{proof}
Define $i:2\to Q$ by $i(0)=a$ and $i(1)=b$, and define
$r:Q\to2$ by
\[
 r(q)=
 \begin{cases}
  0,&q\leq a,\\
  1,&q\nleq a.
 \end{cases}
\]
The map $i$ is Scott continuous because it is monotone and
$2$ is Noetherian. The set $Q\setminus\mathord\downarrow a$
is Scott open, so its characteristic map $r$ is Scott
continuous. The strict inequality $a<b$ gives $ri=\operatorname{id}_2$.
\end{proof}

\begin{proposition}\label{prop:R-function-retract}
If $Q'$ is a Scott-continuous retract of $Q$, then
$[P\to Q']$ is a Scott-continuous retract of $[P\to Q]$ for
every dcpo $P$.
\end{proposition}
\begin{proof}
If $i:Q'\to Q$ and $r:Q\to Q'$ satisfy $ri=\operatorname{id}_{Q'}$,
postcomposition gives maps
\[
 f\longmapsto i\circ f,~
 g\longmapsto r\circ g.
\]
They preserve directed suprema pointwise and their composite
on $[P\to Q']$ is the identity.
\end{proof}

\begin{theorem}\label{thm:R-function-continuous-lattice}
Let $P\in\R$ and let $L$ be a non-singleton continuous
lattice. Then
\[
 [P\to L]\in\R
 ~\Longleftrightarrow~
 \Sig P\text{ is core-compact}.
\]
More generally, for $P\in\R$ and any dcpo $Q$ that is not
an antichain, $[P\to Q]\in\R$ implies that $\Sig P$ is
core-compact.
\end{theorem}
\begin{proof}
For the more general assertion, Lemma~\ref{lem:R-two-retract}
and Proposition~\ref{prop:R-function-retract} make $[P\to2]$
a retract of $[P\to Q]$. Retract closure and
Theorem~\ref{thm:R-open-lattice} imply core-compactness.
This applies in particular to every non-singleton continuous lattice.

Conversely, suppose that $\Sig P$ is core-compact.
The classical function-space theorem
of \citet[Theorem~II-4.7]{Gierz} says that $[P\to L]$
is a continuous lattice: the two hypotheses are precisely
the continuity of $\mathcal O(\Sig P)$ and of $L$.
It therefore belongs to $\R$.
\end{proof}

\begin{proposition}\label{prop:R-Noetherian-complete-target}
Let $N$ be a Noetherian dcpo and let $L\in\R$ be a
complete lattice. Then $[N\to L]\in\R$.
No continuity assumption on the lattice $L$ is required.
\end{proposition}
\begin{proof}
The object $L$ is pointed, so closure under arbitrary
products of pointed objects gives $L^N\in\R$.
Every monotone map from $N$ to $L$ is Scott continuous,
because every directed subset of $N$ has a greatest element.
Define
\[
 r:L^N\longrightarrow[N\to L],
 ~
 r(f)(x)=\bigvee_{y\leq x}f(y).
\]
The map $r(f)$ is monotone and hence belongs to the
indicated function dcpo. The map $r$ preserves directed
suprema: for a directed family $(f_i)$, interchange of
joins gives
\[
 r\!\left(\bigvee_i f_i\right)(x)
 =\bigvee_{y\leq x}\bigvee_i f_i(y)
 =\bigvee_i\bigvee_{y\leq x}f_i(y)
 =\bigvee_i r(f_i)(x).
\]
The inclusion $e:[N\to L]\to L^N$ is Scott continuous,
since directed suprema are pointwise. Monotonicity of
$f\in[N\to L]$ and the inclusion $x\in\mathord\downarrow x$
give $re(f)=f$. Thus $[N\to L]$ is a retract of $L^N$
and belongs to $\R$.
\end{proof}

\begin{proposition}\label{prop:R-antichain-input}
Let $A$ be a nonempty antichain and let $Q\in\R$.
If $A$ is finite or $Q$ is pointed, then $[A\to Q]\in\R$.
\end{proposition}
\begin{proof}
Every map from $A$ to $Q$ is Scott continuous, so
$[A\to Q]\cong Q^A$. Apply closure under finite products,
or closure under arbitrary products of pointed objects,
respectively.
\end{proof}

\begin{remark}\label{rem:R-function-degenerate}
The non-singleton assumption on $L$ is essential:
$[P\to\mathbf1]\cong\mathbf1$ for every $P$.
More generally, if $Q$ is a nonempty antichain, then
$[P\to Q]$ is a nonempty antichain in the pointwise order.
It has an empty complete test family and belongs to $\C$,
irrespective of $P$.
Also, for any nonempty $P$, constant functions and evaluation
at a fixed point make $Q$ a retract of $[P\to Q]$.
Thus membership of $[P\to Q]$ in $\R$ always implies
membership of its codomain $Q$.
\end{remark}

\begin{example}\label{ex:R-Johnstone-not-corecompact}
Let $J=\mathbb N\times(\mathbb N\cup\{\infty\})$ be Johnstone's
dcpo \citep{Johnstone}, ordered by
\[
 (a,b)\leq(c,d)
 ~\Longleftrightarrow~
 (a=c\text{ and }b\leq d)
 \ \text{or}\ (d=\infty\text{ and }b\leq c).
\]
Every directed subset of $J$ either has a greatest element or is cofinal
in a column $D_m=\{(m,n):n\in\N\}$, whose supremum is $(m,\infty)$.
Consequently the columns form a countable complete test family and
$J\in\C$. Its Scott space is not core-compact.

Indeed, let $V$ be any nonempty Scott-open subset of $J$.
It contains a finite-height point $(m,k)$, so it contains
$(j,\infty)$ for every $j\geq k$. For every $j\geq k$,
Scott openness supplies $b_j\in\mathbb N$ with $(j,b_j)\in V$.
For the finitely many $j<k$, put $b_j=0$.
For $n\in\mathbb N$ define
\[
 W_n=
 \{(j,\infty):j\in\mathbb N\}
 \ \cup\ \{(j,h):j<n,\ h\in\mathbb N\}
 \ \cup\ \{(j,h):j\geq n,\ h>b_j\}.
\]
Each $W_n$ is upper and contains a final segment of the
finite-height points in every column. The description of
directed suprema in $J$ therefore shows that it is Scott open.
Moreover, $W_n\subseteq W_{n+1}$ and $\bigcup_nW_n=J$.
For every $n$, choosing $j\geq\max\{n,k\}$ gives
$(j,b_j)\in V\setminus W_n$.
Thus $V\not\ll J$ in $\mathcal O(\Sig J)$.
Since no nonempty open is way below the top open $J$,
the lattice $\mathcal O(\Sig J)$ is not continuous.
\end{example}

This non-core-compactness, and the corresponding strict
inequality between Scott and product topologies on
$J\times\mathcal O(\Sig J)$, are classical. One published
account appears in \citet[Example~4.4]{Hertling2022}.
The deduction that the open-set lattice lies outside
$\R$ uses the present product-compatibility theorem.

\begin{lemma}\label{lem:R-internal-exponential}
Let $\mathcal A$ be a full subcategory of $\mathbf{DCPO}$
containing $\mathbf1$ and $2$ and closed under finite
products in $\mathbf{DCPO}$. If an exponential $Q^P$
exists internally in $\mathcal A$, then its underlying
dcpo is order isomorphic to $[P\to Q]$.
\end{lemma}
\begin{proof}
Write $E$ for the internal exponential and
$\operatorname{ev}:E\times P\to Q$ for evaluation.
The exponential property at $\mathbf1$ identifies each
$e\in E$ with the Scott-continuous map
$f_e(x)=\operatorname{ev}(e,x)$, and gives a bijection
$E\to[P\to Q]$.
Monotonicity of evaluation makes this bijection monotone.

For the converse, suppose $f\leq g$ pointwise. Define
$h:2\times P\to Q$ by $h(0,x)=f(x)$ and $h(1,x)=g(x)$.
This is Scott continuous. To check preservation of directed
suprema, a directed set whose first-coordinate supremum is
$0$ lies entirely in the $0$ slice; if that supremum is $1$,
the part in the $1$ slice is nonempty and cofinal.
The claim then follows from Scott continuity of $f$ or $g$.
By fullness, $h$ is a morphism of $\mathcal A$.
Its transpose $k:2\to E$ is monotone and has endpoints
$e_f,e_g$. Thus $e_f\leq e_g$, proving that the bijection
reflects order.
\end{proof}

\begin{theorem}\label{thm:R-not-ccc}
The category $\R$ is not cartesian closed.
More precisely, $J,2\in\C\subseteq\R$, but
\[
 [J\to2]\cong\mathcal O(\Sig J)\notin\R,
\]
and the internal exponential $2^J$ does not exist in $\R$.
\end{theorem}
\begin{proof}
Johnstone's dcpo has a countable complete test family, and
$2$ is finite. Example~\ref{ex:R-Johnstone-not-corecompact}
and Theorem~\ref{thm:R-open-lattice} exclude $[J\to2]$.
Lemma~\ref{lem:R-internal-exponential} excludes any different
internal exponential.
\end{proof}

\begin{theorem}\label{thm:R-ccc-product-no-go}
Let $\mathcal A$ be a full subcategory of $\mathbf{DCPO}$
containing $\mathbf1$ and $2$ and closed under finite products in
$\mathbf{DCPO}$. Suppose that its Scott-space functor
preserves these products. If $\mathcal A$ is cartesian
closed, then $\Sig P$ is core-compact for every $P\in\mathcal A$.
Consequently no such cartesian closed category can contain
Johnstone's dcpo. In particular, no full enlargement of
$\C$ can be both cartesian closed and preserve the
Scott-product equality for all of its pairs of objects.
\end{theorem}
\begin{proof}
An internal exponential $2^P$ is order isomorphic to
$[P\to2]\cong\mathcal O(\Sig P)$ by
Lemma~\ref{lem:R-internal-exponential}. Product preservation,
transported along this isomorphism, gives the topology
equality in Lemma~\ref{lem:R-membership-evaluation}.
Thus $\Sig P$ is core-compact. The remaining assertions
follow from Example~\ref{ex:R-Johnstone-not-corecompact}
and $J\in\C$. In the last assertion, any internal finite
products in a full enlargement are ambient products by
Lemma~\ref{obs:internal-limits} below.
\end{proof}

\begin{remark}\label{rem:R-old-function-counterexample}
The counterexample $[H\to2]\notin\C$ from
\citet[Proposition~6.9]{XuCompanion}, where
$H=\{\bot,\top\}\cup\mathbb N$ has
$\bot<n<\top$ and its natural-number elements are pairwise
incomparable, does not exclude membership in $\R$.
Indeed, for any Noetherian poset $P$ its Scott topology is
the lattice of upper sets. This lattice is algebraic:
finite unions of principal upper sets are compact and
every upper set is their directed union.
Hence $[H\to2]\cong\mathcal O(\Sig H)$ is an algebraic
complete lattice and belongs to $\R$.
More generally, $[P\to L]\in\R$ whenever $P$ is
Noetherian and $L$ is a continuous lattice.
Proposition~\ref{prop:R-Noetherian-complete-target}
allows any complete lattice $L\in\R$ in this last
assertion, even when it is not continuous.
\end{remark}

\section{Limits, colimits and adjoints}\label{sec:obstructions}

The open-set lattice $L=\mathcal O(\Sig J)$ lies outside $\R$ by
Theorem~\ref{thm:R-not-ccc}. We now use it to construct nonempty
limit and colimit diagrams whose universal objects do not exist in $\R$.
Every powerset and every antichain occurring below already belongs to $\C$.

\Needspace{5\baselineskip}
\subsection{Internal limits and the two-element chain}

\begin{lemma}\label{obs:internal-limits}
Let $\mathcal A$ be a full subcategory of nonempty dcpos containing
$\mathbf1$ and $2$.  If a small diagram in $\mathcal A$ has a limit
in $\mathcal A$, its limiting cone is also a limit in
$\mathbf{DCPO}$.
\end{lemma}
\begin{proof}
The usual ambient limit is the set $L$ of compatible tuples,
ordered coordinatewise, provided that this set is nonempty.
It is closed under coordinatewise directed suprema.  Suppose
$(E,(e_i)_i)$ is an internal limiting cone.  Its comparison map
$u:E\to L$ is Scott continuous.  The universal property tested
on $\mathbf1$ says that $u$ is a bijection: compatible tuples are
exactly cones with vertex $\mathbf1$.  In particular, $L$ is
nonempty.  If $x\leq y$ in $L$, their coordinates define a cone
with vertex $2$.  Its unique factorization through $E$ is
monotone, so $u^{-1}(x)\leq u^{-1}(y)$.  Hence $u$ is an order
isomorphism and therefore a dcpo isomorphism.
\end{proof}

\begin{lemma}\label{obs:local-reflection-limit}
Let $\mathcal A$ be a full subcategory of dcpos and let $L$ be
an ambient limit of a diagram in $\mathcal A$.  If $L$ has an
$\mathcal A$-reflection $\eta:L\to A$, then $\eta$ is an
isomorphism.  Consequently, an ambient limit not isomorphic to
an object of $\mathcal A$ has no $\mathcal A$-reflection.
\end{lemma}
\begin{proof}
Write $p_i:L\to A_i$ for the limiting projections.  Factor each
$p_i$ uniquely as $q_i\eta$, with $q_i:A\to A_i$.
Uniqueness in the reflection property implies the compatibility
of the $q_i$.  The ambient limit property gives $r:A\to L$
with $p_ir=q_i$ for every $i$.  Thus $r\eta=\operatorname{id}_L$.
Now $(\eta r)\eta=\eta=\operatorname{id}_A\eta$; uniqueness in
the reflection property gives $\eta r=\operatorname{id}_A$.
\end{proof}

\begin{lemma}\label{obs:coreflection-generators}
Let $\mathcal A$ be a full subcategory of nonempty dcpos containing
$\mathbf1$ and $2$.  Every $\mathcal A$-coreflection
$\varepsilon:A\to P$ is an isomorphism. Thus a proper replete full
subcategory containing these objects cannot be coreflective.
\end{lemma}
\begin{proof}
The coreflection property on $\mathbf1$ makes $\varepsilon$ a
bijection on underlying sets.  For $x\leq y$ in $P$, the map
$2\to P$ with values $x,y$ has a Scott-continuous factorization
through $\varepsilon$.  Its endpoints are necessarily
$\varepsilon^{-1}(x),\varepsilon^{-1}(y)$, so the inverse is
monotone.  A bijective order isomorphism of dcpos preserves
directed suprema in both directions.
\end{proof}

\subsection{A nonempty equalizer which does not exist internally}

\begin{theorem}\label{obs:explicit-equalizer}
There are Scott-continuous maps between countably based
algebraic complete lattices in $\mathcal C$ whose equalizer
in $\mathbf{DCPO}$ is nonempty but whose equalizer does not
exist in $\mathcal R$.
More precisely, the lattice $L=\mathcal O(\Sigma J)$ in
Example~\ref{ex:R-Johnstone-not-corecompact} is such an ambient
equalizer.  It has no $\mathcal R$-reflection.
\end{theorem}
\begin{proof}
Let $D_m=\{(m,n):n\in\N\}$, let
$K=\{(x,y)\in J\times J:x\leq y\}$, and put
\[
 B=\mathcal P(J),~
 Z=\mathcal P(K)\times\mathcal P(\mathbb N).
\]
Both index sets are countable, so $B$ and $Z$ are countably
based algebraic complete lattices and belong to $\mathcal C$.
Define $f,g:B\to Z$ by
\[
 \begin{aligned}
 f(S)&=\bigl(\{(x,y)\in K:x\in S\},
              \{m:(m,\infty)\in S\}\bigr),\\
 g(S)&=\bigl(\{(x,y)\in K:x,y\in S\},
              \{m:S\cap D_m\ne\varnothing\}\bigr).
 \end{aligned}
\]
These maps are monotone and preserve directed unions.
For the only finite-conjunction test, if $x$ and $y$ both
belong to a directed union, one member of that family contains
both.  The remaining tests use membership of a single point
or intersection with a fixed set, and preserve unions directly.
Thus $f$ and $g$ are Scott continuous.

Equality of the first coordinates says exactly that $S$ is
upper in $J$.  For an upper $S$, equality of the second
coordinates says exactly that $S$ passes every column test
$D_m$.  Hence
\[
 \{S\subseteq J:f(S)=g(S)\}=\mathcal O(\Sigma J)=L.
\]
The inclusion $j:L\to B$ preserves directed suprema, since
these are unions.  It is the ambient equalizer: any Scott-
continuous map into $B$ equalizing $f,g$ has image in $L$,
and its factorization preserves the same directed unions.

Since $L\notin\mathcal R$, Lemma~\ref{obs:internal-limits}
excludes an internal equalizer, including any candidate
with a different underlying set or order.  Finally,
Lemma~\ref{obs:local-reflection-limit} shows that $L$ has
no $\mathcal R$-reflection.
\end{proof}

\begin{corollary}\label{obs:no-adjoints}
The inclusion $\mathcal R\hookrightarrow\mathbf{DCPO}$ has
neither a left adjoint nor a right adjoint.
The category $\mathcal R$ does not have all equalizers or all
pullbacks, even when the corresponding ambient limit is nonempty.
It is not closed under subdcpos whose directed suprema agree
with the ambient ones.
\end{corollary}
\begin{proof}
Theorem~\ref{obs:explicit-equalizer} excludes a left adjoint.
It also makes $\mathcal R$ a proper replete full subcategory, so
Lemma~\ref{obs:coreflection-generators} excludes a right adjoint.
The equalizer failure is explicit.  Since finite products
exist in $\mathcal R$, this equalizer would be obtained as
the pullback of $(f,g):B\to Z\times Z$ along the diagonal
$Z\to Z\times Z$; thus that pullback does not exist either.
The inclusion $L\subseteq\mathcal P(J)$ gives the claimed
failure of subdcpo closure.
\end{proof}

\begin{remark}\label{obs:subdcpo-scope}
The subdcpo $L\subseteq\mathcal P(J)$ above is neither Scott
open nor Scott closed in the ambient powerset.  It contains
both $\varnothing$ and $J$ but is a proper subset.  A Scott-
open subset containing the ambient least element is the whole
poset; a Scott-closed subset containing the ambient greatest
element is also the whole poset.  Consequently this example
does not settle Scott-open or Scott-closed heredity of
$\mathcal R$.
\end{remark}

\subsection{Coequalizers and pushouts}

\begin{lemma}\label{obs:complete-lattice-quotient}
Let $L$ be a nonempty complete lattice and let
\[
 q:\mathcal P(L)\to L,~ q(S)=\bigvee S,
\]
where $q(\varnothing)=\bot_L$.  Give
\[
 E=\{(S,T)\in\mathcal P(L)^2:\bigvee S=\bigvee T\}
\]
the discrete order, and let $a,b:E\to\mathcal P(L)$ be the
two coordinate maps.  Then $q$ is their coequalizer in
$\mathbf{DCPO}$.
\end{lemma}
\begin{proof}
Every map from the antichain $E$ is Scott continuous, and $q$
preserves directed suprema, indeed arbitrary joins.  Suppose
$h:\mathcal P(L)\to X$ is Scott continuous and $ha=hb$.
Constancy on the fibers of $q$ forces the unique factorization
\[
 h=\bar hq,~ \bar h(x)=h(\{x\}).
\]
For $x\leq y$, the sets $\{x,y\}$ and $\{y\}$ have the same
join.  Therefore
\[
 \bar h(x)=h(\{x\})\leq h(\{x,y\})=h(\{y\})=\bar h(y).
\]
If $D\subseteq L$ is directed, its finite subsets, including
the empty subset, form a directed family in $\mathcal P(L)$
with union $D$.  Thus
\[
 \bar h(\bigvee D)=h(D)
 =\bigvee_{F\subseteq D\text{ finite}}h(F)
 =\bigvee_{F\subseteq D\text{ finite}}\bar h(\bigvee F)
 =\bigvee_{d\in D}\bar h(d).
\]
The last equality follows because each finite join of members
of $D$ is below a member of $D$, and singleton subsets occur.
This includes $F=\varnothing$, since $D$ is nonempty.
Hence $\bar h$ is Scott continuous, proving the universal
property.
\end{proof}

\begin{theorem}\label{obs:internal-coequalizer}
There are parallel arrows between objects of $\mathcal C$
whose coequalizer exists in $\mathbf{DCPO}$ but not in
$\mathcal R$.  There is also a span of objects of $\mathcal C$
whose ambient pushout exists but whose pushout in
$\mathcal R$ does not exist.
\end{theorem}
\begin{proof}
Take $L=\mathcal O(\Sigma J)$ and use the maps $a,b$ of
Lemma~\ref{obs:complete-lattice-quotient}.  The antichain $E$
and powerset $\mathcal P(L)$ both belong to $\mathcal C$.
Suppose that $c:\mathcal P(L)\to A$ were their coequalizer
in $\mathcal R$.  The ambient coequalizer property gives a
Scott-continuous $u:L\to A$ with $c=uq$.

For every $X\in\mathcal R$ and Scott-continuous $v:L\to X$,
the map $vq$ equalizes $a,b$.  Hence it factors uniquely as
$kc$, with $k:A\to X$.  Since $q$ is surjective, $ku=v$.
Conversely, any $k$ with $ku=v$ satisfies $kc=vq$, so the
factorization through $u$ is unique.  Thus $u$ would be an
$\mathcal R$-reflection of $L$, contradicting
Theorem~\ref{obs:explicit-equalizer}.

For the pushout, consider the span
\[
 \mathcal P(L)\ \xleftarrow{[a,b]}\ E\amalg E
 \xrightarrow{\nabla}\ E,
\]
where $\nabla$ is the fold map.  A cocone with target $X$
is exactly a map $h:\mathcal P(L)\to X$ satisfying $ha=hb$,
together with the forced common map $ha:E\to X$.
Thus a pushout in $\mathcal R$ would be the excluded
coequalizer.  In the ambient category the pushout is $L$,
with maps $q$ and $qa=qb$.  The source $E\amalg E$ is again
an antichain, so every object of the span lies in $\mathcal C$.
\end{proof}

\subsection{Products and sobriety}

Recall that a space is sober if every nonempty irreducible closed set
is the closure of a unique point. The semilattice argument in the next
proposition is classical; see \citet[Corollary~II-1.12]{Gierz} or
\citet[Section~6]{Hertling2022}. We include the proof to make the
exclusion criterion explicit.

\begin{proposition}\label{obs:square-obstruction}
If a dcpo $P$ satisfies
\[
 \sigma(P\times P)\ne\sigma(P)\times\sigma(P),
\]
then $P\notin\mathcal R$.  More generally, a dcpo $P$ with
binary joins cannot belong to $\mathcal R$ if $\Sigma P$
is nonsober.  In particular, every nonsober complete lattice
is excluded.
\end{proposition}
\begin{proof}
The first statement is the finite-product property of
$\mathcal R$.  Under the equality of square topologies,
the Scott-continuous binary join map is jointly continuous
for the topological product.  If $F$ is nonempty irreducible
and Scott closed, its diagonal is dense in $F\times F$.
The closed set $\vee^{-1}(F)$ contains the diagonal, so it
contains $F\times F$.  Hence $F$ is closed under binary joins,
is directed, and equals $\downarrow\bigvee F$.  This proves
sobriety and the contrapositive assertion.
\end{proof}

\section{Valuations and the Fubini application}\label{sec:valuations}

\subsection{The inherited Fubini identity}
A continuous valuation on a space $X$ is a map $\mu:\mathcal O(X)\to[0,\infty]$ which is strict, monotone, modular, and preserves directed unions. Strictness means $\mu(\varnothing)=0$; modularity means
\[
 \mu(U)+\mu(V)=\mu(U\cup V)+\mu(U\cap V).
\]
A valuation is a subprobability valuation if $\mu(X)\leq1$. The integration below is the usual nonnegative integral with respect to a continuous valuation, allowing the value $\infty$.

\begin{proposition}[Inherited Fubini--Tonelli theorem]\label{prop:inherited-fubini}
Let $P,Q\in\R$, let $\mu,\nu$ be continuous valuations on $\Sig P,\Sig Q$, and let $h:P\times Q\to[0,\infty]$ be Scott continuous. Then
\[
 \int_P\!\left(\int_Q h(p,q)\,d\nu(q)\right)d\mu(p)
 =
 \int_Q\!\left(\int_P h(p,q)\,d\mu(p)\right)d\nu(q).
\]
No finiteness assumption on the masses or integrals is required. For every finite family of objects of $\R$, the corresponding iterated integrals are independent of the order of integration.
\end{proposition}
\begin{proof}
This is \citet[Theorem~4.8]{XuCompanion}. Proposition~\ref{prop:R-basic} makes $h$ lower semicontinuous for the ordinary product of the Scott spaces, so the topological Fubini--Tonelli theorem applies; see \citet[Section~4]{GoubaultJiaTheron}. Its nonnegative form allows both infinite masses and infinite integrals. The finite-family assertion follows by successive interchanges and finite-product closure.
\end{proof}

In particular, the two Jones--Plotkin pairing maps agree on pairs of subprobability valuations whose underlying dcpos lie in $\R$ \citep{JonesPlotkin}. The structural results of this paper give additional ways to recognize objects in this class. This statement does not by itself make the valuation functor an endofunctor of $\R$, nor does it assert centrality against valuations on every dcpo. The latter has a universal quantifier over the whole category; compare \citet{JiaCentral}.

\subsection{Retractions and special valuation spaces}

Write $\mathcal V(P)$ and $\mathcal V_{\leq1}(P)$ for the
dcpos of all continuous $[0,\infty]$-valued valuations and
of continuous subprobability valuations on $\Sig P$,
respectively, ordered pointwise.

\begin{proposition}\label{prop:R-valuation-retracts}
Both $\mathcal V$ and $\mathcal V_{\leq1}$ preserve
Scott-continuous retractions. For either choice $\mathcal W$
of these two functors,
\[
 \mathcal W(P)\in\R\text{ for every }P\in\R
 ~\Longleftrightarrow~
 \mathcal W(A)\in\R\text{ for every }A\in\C.
\]
\end{proposition}
\begin{proof}
For a Scott-continuous $f:P\to Q$, pushforward is
\[
 f_*(\mu)(U)=\mu(f^{-1}(U)).
\]
It preserves directed suprema pointwise. It also preserves
the total mass, so it restricts to subprobability valuations.
If $r:A\to P$ and $e:P\to A$ satisfy $re=\operatorname{id}_P$,
then $r_*e_*=\operatorname{id}$ for both valuation spaces.
Thus the valuation space of $P$ is a retract of that of $A$.
The displayed equivalence follows from retract closure and
$\C\subseteq\R$.
\end{proof}

\begin{proposition}\label{prop:R-chain-valuations}
If $P$ is a nonempty dcpo that is a chain, then both
$\mathcal V(P)$ and $\mathcal V_{\leq1}(P)$ are continuous
lattices. In particular, they belong to $\R$.
\end{proposition}
\begin{proof}
The lattice $\mathcal O(\Sig P)$ is a complete chain,
because its members are upper subsets of a chain.
Every complete chain is continuous: if $x$ is not compact,
its strict lower set is directed with supremum $x$, and
every $y<x$ is way below $x$.
Let $K$ be either $[0,\infty]$ or $[0,1]$. The function
dcpo
\[
 F=[\mathcal O(\Sig P)\to K]
\]
is a continuous lattice by \citet[Theorem~II-4.7]{Gierz}.

Let $F_0=\{f\in F:f(\varnothing)=0\}$.
The inclusion $F_0\to F$ has a Scott-continuous retraction
$r:F\to F_0$ defined by
\[
 r(f)(U)=
 \begin{cases}
  0,&U=\varnothing,\\
  f(U),&U\neq\varnothing.
 \end{cases}
\]
Indeed, in a directed family of opens with nonempty union,
the nonempty members are cofinal; this proves that $r(f)$
is Scott continuous. The map $r$ itself preserves directed
suprema pointwise.

Since $\mathcal O(\Sig P)$ is linearly ordered, modularity
is automatic for every map on it. Thus $F_0$ is precisely
$\mathcal V(P)$ or $\mathcal V_{\leq1}(P)$, respectively.
A Scott-continuous retract of a continuous lattice is
again a continuous lattice: continuity is preserved by
Scott-continuous retractions, and for a retraction
$r:F\to F_0$ with section $e$, the supremum of any
$S\subseteq F_0$ is $r(\bigvee e(S))$.
For completeness, continuity follows because
$\{r(a):a\ll e(q)\}$ is directed with supremum $q$.
If $a\ll e(q)$ and $q\leq\bigvee D$ for a directed
$D\subseteq F_0$, Scott continuity of $e$ gives
$a\leq e(d)$ for some $d\in D$, and hence $r(a)\leq d$.
Thus every such $r(a)$ is way below $q$.
This proves the assertion.
\end{proof}

\begin{proposition}\label{prop:R-antichain-all-valuations}
For every nonempty antichain $A$,
\[
 \mathcal V(A)\cong[0,\infty]^A.
\]
Hence $\mathcal V(A)$ is a continuous lattice and belongs
to $\R$.
\end{proposition}
\begin{proof}
The Scott topology on $A$ is discrete. A continuous
valuation is determined by its weights
$w_a=\mu(\{a\})$, because modularity on finite disjoint
unions and continuity give
\[
 \mu(U)=\sup_{F\subseteq_{\mathrm{fin}}U}\sum_{a\in F}w_a.
\]
Conversely every family $(w_a)_{a\in A}$ of extended
nonnegative weights defines a continuous valuation by this
formula. The correspondences are inverse order
isomorphisms. Products of continuous lattices are
continuous lattices.
\end{proof}

\begin{remark}\label{rem:R-valuations-scope}
The preceding antichain proposition concerns all continuous
valuations. In the subprobability case it identifies the
valuation dcpo only with
\[
 \left\{w\in[0,1]^A:
   \sup_{F\subseteq_{\mathrm{fin}}A}\sum_{a\in F}w_a\leq1
 \right\}.
\]
The product argument does not prove that this subdcpo is
in $\R$. In particular, neither the chain cases nor
the retraction-preservation proposition proves closure
of $\R$ under either valuation functor.
That closure question is left open by the present arguments.
\end{remark}

\section{Concluding remarks and further questions}\label{sec:comparison}
Table~\ref{tab:comparison} records the principal similarities and differences. The entries for $\C$ are proved in \citet[Sections~4--6]{XuCompanion}; the entries for $\R$ follow from the results above. ``Not settled'' refers to the present investigation and is not a claim that a question has been established as open in the literature.

\begin{table}[htbp]
\caption{Comparison of the product class and its retract closure.}
\label{tab:comparison}
\centering\small
\ifdefined\compactversion\else\doublespacing\fi
\renewcommand{\arraystretch}{1.15}
\begin{tabular}{@{}p{.55\textwidth}p{.15\textwidth}p{.21\textwidth}@{}}
\toprule
Property & $\C$ & $\R$\\
\midrule
Closed under Scott-continuous retracts & No & Yes\\
All idempotents split & No & Yes\\
Finite products with product Scott topology & Yes & Yes\\
Products with at most finitely many nonpointed factors, with product Scott topology & Yes & Yes\\
Contains every continuous lattice & No & Yes\\
Contains every nonempty dcpo chain & No & Yes\\
Closed under principal ideals & Yes & Yes\\
Has all finite nonempty coproducts & No & Yes\\
Has an initial object & No & No\\
Has all equalizers or all pullbacks & No & No\\
Has all coequalizers or all pushouts & No & No\\
Is reflective or coreflective in $\DCPO$ & No & No\\
Is cartesian closed & No & No\\
Closed under arbitrary order products & No & Not settled\\
Closed under arbitrary nonempty coproducts & No & Not settled\\
\bottomrule
\end{tabular}
\end{table}

Two earlier obstructions illustrate why separate proofs were needed. The disjoint union $\mathbf1\amalg\mathcal P(\N)$ does not belong to $\C$, but it belongs to $\R$ by Proposition~\ref{pos:coproduct-from-product}. Likewise, the function dcpo $[H\to2]$ of Remark~\ref{rem:R-old-function-counterexample} moves into $\R$, although $[J\to2]$ does not. Also $\mathcal V_{\leq1}(\mathbf1)\cong[0,1]$ now belongs to $\R$, so the one-point valuation obstruction for $\C$ disappears. None of these repairs implies the corresponding unrestricted closure property.

\begin{question}\label{question:products}
Is $\R$ closed under arbitrary order products? In particular, for which infinite index sets $I$ does $(\omega^*)^I$ belong to $\R$, where $\omega^*=(\N,\geq)$?
\end{question}

Theorem~\ref{pos:almost-pointed-products} settles the case with at most finitely many nonpointed factors. The nonmembership of infinite powers of $\omega^*$ in $\C$ does not answer Question~\ref{question:products}. Nor does failure of the infinite Scott-product equality: an infinite product of two-point antichains is itself an antichain in $\C$, although its Scott topology is discrete and differs from the ordinary product topology. Nonreflectivity of $\R$, proved using an equalizer, also does not imply failure of arbitrary product closure.

\begin{question}\label{question:coproducts}
Does $\R$ have all nonempty coproducts?
\end{question}

Proposition~\ref{pos:coproduct-from-product} reduces a particular coproduct to membership of the corresponding product. It therefore gives all coproducts of families with at most finitely many nonpointed members, as well as every nonempty copower $A\times P$ of a fixed $P\in\R$: an antichain $A$ belongs to $\C$ and finite products remain in $\R$. The unrestricted coproduct question is not resolved by these constructions.

\begin{question}\label{question:continuous}
Does every continuous dcpo belong to $\R$? Equivalently, does every algebraic dcpo belong to $\R$?
\end{question}

For the equivalence, an algebraic dcpo is continuous, and every continuous dcpo $P$ is a Scott-continuous retract of its algebraic ideal completion. Explicitly, let $\operatorname{Idl}(P)$ be the nonempty directed lower subsets of $P$, ordered by inclusion. It is algebraic, with principal ideals as compact elements. The maps
\[
 p\longmapsto\{x:x\ll p\},
 ~ I\longmapsto\sup I
\]
are Scott continuous by interpolation and directed unions, and their composite is $\id_P$. Thus inclusion of all algebraic dcpos would imply inclusion of all continuous dcpos. The positive results above establish continuous lattices, dcpo chains, and the constructions justified in Section~\ref{sec:positive}; they do not establish the general assertion.

\begin{question}\label{question:subdcpos}
Is $\R$ closed under nonempty Scott-open subdcpos, or under nonempty Scott-closed subdcpos?
\end{question}

Principal ideals, pointed Scott-open subdcpos, and the join intervals of Proposition~\ref{pos:join-intervals} are covered by our positive results. The equalizer $\mathcal O(\Sig J)\subseteq\mathcal P(J)$ proves failure of closure under arbitrary subdcpos with inherited directed suprema, but it is neither Scott open nor Scott closed in that powerset lattice. Hence it does not answer either part of Question~\ref{question:subdcpos}.

\begin{question}\label{question:valuations}
Does either $\mathcal V$ or $\mathcal V_{\leq1}$ map every object of $\R$ to an object of $\R$?
\end{question}

Proposition~\ref{prop:R-valuation-retracts} reduces this to checking the original product class $\C$. The chain cases and the unrestricted valuation spaces on antichains give positive examples. An affirmative answer for the subprobability functor would allow the usual valuation monad to restrict to $\R$; the inherited Fubini identity would then give its commutativity there. At present the objectwise Fubini theorem and this endofunctor question remain distinct.

The results distinguish three requirements relevant to probabilistic denotational semantics: compatibility of finite Scott products, closure under function spaces, and closure under valuation spaces. The first holds throughout $\R$. The second has the exact core-compactness criterion of Theorem~\ref{thm:R-function-continuous-lattice} for continuous-lattice codomains, and fails in general. The third is supported by the special cases of Section~\ref{sec:valuations} but remains unresolved in full generality. Theorem~\ref{thm:R-ccc-product-no-go} further shows that a full enlargement containing $J$ cannot retain compatible finite Scott products and provide all exponentials. It does not resolve the valuation-closure enlargement question in \citet[Question~7.3]{XuCompanion}, where cartesian closure is not required. These distinctions delimit what this order-theoretic approach to the Jones--Plotkin problem currently provides.

\section*{Financial support}
This work was supported by the National Natural Science Foundation of China (Grant Nos.\ 12471070 and 12071199).

\section*{Declaration of generative AI assistance}
During manuscript preparation and revision on 30 November and 3 December 2026, the author used ChatGPT (OpenAI; GPT-6 Astra Pro for the revision of 3 December 2026; available at \url{https://chatgpt.com}) for language editing, organization of the exposition, literature cross-checking, and assistance with checking mathematical arguments. The author's manuscripts were supplied with the author's permission for this use; scholarly sources were consulted for reference verification. The author reviewed and edited the content as needed and takes full responsibility for the mathematical arguments, references and final manuscript.

\section*{Competing interests}
The author declares none.

\end{document}